\documentclass[11pt,a4paper]{article}
\usepackage[T1]{fontenc}
\usepackage{lmodern}
\usepackage[margin=1in]{geometry}
\usepackage{amsmath,amssymb,amsthm}
\usepackage{enumitem}
\usepackage[hidelinks]{hyperref}
\usepackage{xurl}

\theoremstyle{plain}
\newtheorem{theorem}{Theorem}[section]
\newtheorem{lemma}[theorem]{Lemma}
\newtheorem{proposition}[theorem]{Proposition}
\newtheorem{corollary}[theorem]{Corollary}
\newtheorem{conjecture}[theorem]{Conjecture}
\newtheorem{question}[theorem]{Question}
\theoremstyle{definition}
\newtheorem{definition}[theorem]{Definition}
\newtheorem{remark}[theorem]{Remark}

\newcommand{\cP}{\mathcal{P}}
\newcommand{\cC}{\mathcal{C}}
\newcommand{\cB}{\mathcal{B}}
\newcommand{\cQ}{\mathcal{Q}}
\newcommand{\low}{\operatorname{low}}
\newcommand{\ext}[1]{\widetilde{#1}}

\title{Proof of Linial's conjectures on path partitions and colourings of digraphs}
\author{%
Hui Lei\thanks{\raggedright School of Statistics and Data Science, LPMC and KLMDASR,
    Nankai University.{\tt hlei@nankai.edu.cn}.}
  \hspace{2mm}
Yongtang Shi\thanks{School of Mathematical Sciences and LPMC,
    Nankai University. {\tt shi@nankai.edu.cn}.}
    \hspace{2mm}
   Zhenyu Yang\thanks{\raggedright School of Statistics and Data Science, LPMC and KLMDASR,
    Nankai University. {\tt yangzhenyu@mail.nankai.edu.cn}.}
}
\date{}

\begin{document}
\maketitle

\begin{abstract}
Let $D$ be a digraph. For a positive integer $s$, the $s$-norm of a family of pairwise disjoint sets is the sum of $\min\{s,|A|\}$ over its members $A$. Let $\pi_s(D)$ denote the minimum $s$-norm of a partition of $V(D)$ into directed paths, and let $\alpha_s(D)$ denote the maximum number of vertices of $D$ covered by $s$ stable sets. For a positive integer $k$, let $\chi_k(D)$ denote the minimum $k$-norm of a proper colouring of $D$, and let $\lambda_k(D)$ denote the maximum number of vertices of $D$ covered by at most $k$ vertex-disjoint directed paths. We prove that $\pi_s(D)\le\alpha_s(D)$ and $\chi_k(D)\le\lambda_k(D)$ for every digraph $D$ and all positive integers $s$ and $k$. This confirms two conjectures of Linial. 

The two conjectures have stronger versions, due to Berge and to Aharoni, Hartman and Hoffman, which ask for a colouring that is orthogonal to a given optimal path partition or to a given optimal family of paths. We prove that the conjecture of Aharoni, Hartman and Hoffman is equivalent to the conjecture of Berge restricted to path partitions in which every path with fewer than $s$ vertices has one vertex. This answers a question of Hartman. As a consequence, in a digraph with $n$ vertices every family of $k\ge n/3$ vertex-disjoint paths which covers $\lambda_k(D)$ vertices has an orthogonal colouring.

\noindent\textbf{Keywords:} digraph, path partition, path pack, stable set, Linial's conjectures, Berge's conjecture, orthogonal colouring.

\end{abstract}

\section{Introduction}\label{sec:intro}

All digraphs in this paper are finite and have no loops or parallel arcs, but they may contain $2$-cycles, that is, pairs of opposite arcs. An \emph{oriented graph} is a digraph with no $2$-cycle. All paths and cycles in digraphs are directed. A path may consist of a single vertex, and the \emph{order} of a path $P$, denoted by $|P|$, is the number of its vertices. For a digraph $D$, let $\lambda(D)$ denote the maximum order of a path in $D$; a path of order $\lambda(D)$ is called a \emph{longest path} of $D$. Two vertices of $D$ are \emph{adjacent} if there is an arc between them, and a set of vertices of $D$ is \emph{stable} if no two of its vertices are adjacent. For a set $Y\subseteq V(D)$, we write $D[Y]$ for the subdigraph of $D$ induced by $Y$ and $D-Y$ for $D[V(D)\setminus Y]$. The \emph{converse} of $D$ is the digraph obtained from $D$ by reversing all arcs. Terminology and notation not introduced here follow~\cite{BJG}.

\subsection{Linial's conjectures}

In the transitive acyclic digraph of a finite poset, paths correspond to chains and stable sets to
antichains. Dilworth's theorem~\cite{Dilworth} equates the minimum number of chains in a partition
of the poset with the maximum size of an antichain. Mirsky's theorem~\cite{Mirsky} interchanges
chains and antichains. Gallai and Milgram~\cite{GM} proved that for every digraph $D$, the vertex
set $V(D)$ can be partitioned into at most $\alpha(D)$ paths. In particular, every tournament has a
Hamilton path, as shown by R\'edei. The Gallai--Hasse--Roy--Vitaver
theorem~\cite{Gallai,Hasse,Roy,Vitaver} states that $V(D)$ can be partitioned into at most
$\lambda(D)$ stable sets.

Greene and Kleitman~\cite{GK} extended Dilworth's theorem by considering the union of several
antichains. Greene~\cite{Greene} obtained the corresponding extension of Mirsky's theorem for unions
of chains. Frank~\cite{Frank} gave a common proof by network flows. To state these results for digraphs we need the following parameters. 

Let $D$ be a digraph with $n$ vertices. A \emph{path partition} of $D$ is a family of vertex-disjoint paths of $D$ which together contain all vertices of $D$. A \emph{proper colouring} of $D$ is a partition of $V(D)$ into stable sets, which are called its \emph{colour classes}. For a positive integer $s$, the \emph{$s$-norm} of a family $\mathcal{A}$ of pairwise disjoint sets is $\sum_{A\in\mathcal{A}}\min\{s,|A|\}$, and we define the $s$-norm of a path partition by identifying each path with its vertex set. For positive integers $s$ and $k$, let
\begin{itemize}[nosep]
\item $\pi_s(D)$ be the minimum $s$-norm of a path partition of $D$;
\item $\alpha_s(D)$ be the maximum number of vertices of $D$ covered by $s$ pairwise disjoint stable sets;
\item $\chi_k(D)$ be the minimum $k$-norm of a proper colouring of $D$;
\item $\lambda_k(D)$ be the maximum number of vertices of $D$ covered by a \emph{$k$-pack}, that is, by a family of at most $k$ vertex-disjoint paths.
\end{itemize}
The stable sets in the definition of $\alpha_s(D)$ may be empty. Thus $\pi_1(D)$ is the minimum number of paths in a path partition of $D$, $\alpha_1(D)=\alpha(D)$, $\lambda_1(D)=\lambda(D)$, and $\chi_1(D)$ is the chromatic number of the underlying graph of $D$, which we denote by $\chi(D)$. We also set $\pi_0(D)=\alpha_0(D)=\chi_0(D)=\lambda_0(D)=0$, and all four parameters of the digraph with no vertices are zero.

A path with $p$ vertices meets the union of $s$ stable sets of the transitive acyclic digraph of a poset in at most $\min\{s,p\}$ vertices, and a stable set with $c$ vertices meets the union of at most $k$ disjoint paths in at most $\min\{k,c\}$ vertices. Hence $\alpha_s(D)\le\pi_s(D)$ and $\lambda_k(D)\le\chi_k(D)$ if $D$ is such a digraph. The theorems of Greene and Kleitman and of Greene state that in this case
\[
\pi_s(D)=\alpha_s(D)\qquad\text{and}\qquad \chi_k(D)=\lambda_k(D)
\]
for all positive integers $s$ and $k$. For arbitrary digraphs neither equality holds. For instance, if $D$ is the path $xyz$, then the stable set $\{x,z\}$ meets the path twice, and we have $\pi_1(D)=1<2=\alpha_1(D)$ and $\chi_1(D)=2<3=\lambda_1(D)$. In 1981, Linial~\cite{Linial} asked whether one inequality in each of the two equalities remains true for all digraphs. The two statements are known as Linial's conjecture and Linial's dual conjecture.

\begin{conjecture}[{Linial~\cite{Linial}}]\label{conj:primal}
For every digraph $D$ and every positive integer $s$, we have $\pi_s(D)\le\alpha_s(D)$.
\end{conjecture}

\begin{conjecture}[{Linial's dual~\cite{Linial}}]\label{conj:dual}
For every digraph $D$ and every positive integer $k$, we have $\chi_k(D)\le\lambda_k(D)$.
\end{conjecture}

Conjecture~\ref{conj:primal} is a common generalisation of the Gallai--Milgram theorem and the Gallai--Hasse--Roy--Vitaver theorem; see Havet~\cite[Section~3.1]{Havet}. Indeed, for $s=1$ it states that $D$ has a path partition with at most $\alpha(D)$ paths. For $s=\lambda(D)$ we have $\pi_s(D)=n$, so it states that $\lambda(D)$ stable sets cover $V(D)$. Conjecture~\ref{conj:dual} contains the same two theorems in the opposite order. For $k=1$ it states that $\chi(D)\le\lambda(D)$. For $k=\alpha(D)$ we have $\chi_k(D)=n$, so it states that $\alpha(D)$ disjoint paths cover $V(D)$. Conjecture~\ref{conj:primal} is also listed in the Open Problem Garden~\cite{OPG}.

Both conjectures are known for acyclic digraphs. Conjecture~\ref{conj:primal} was proved in this case by Linial~\cite{Linial} and, independently, by Cameron~\cite{CamTh}, and Conjecture~\ref{conj:dual} by Saks~\cite{Saks} and by Hoffman~\cite{Hoffman}; see also~\cite{AHH,Hartman09,Cameron,Saks79}. For general digraphs, Conjecture~\ref{conj:primal} was known for $s\in\{1,2\}$ and for $s\ge\lambda(D)-3$~\cite{BH2,BH,Herskovics,Linial78}, for digraphs which have a path partition of minimum $s$-norm consisting of paths of order at least $s$~\cite{AH}, and for digraphs $D$ containing a path $P$ such that $D-V(P)$ has no arcs~\cite{Spine}. Sridharan~\cite{Sri} proved a case of the stronger conjecture of Berge, which is discussed in Section~\ref{sec:introorth}, under a restriction on the intersections of cycles. Conjecture~\ref{conj:dual} was known for digraphs which have a $k$-pack covering $\lambda_k(D)$ vertices and containing a path of order $1$, and for bipartite digraphs and split digraphs~\cite{HSH}. Both conjectures were known for locally in-semicomplete and locally out-semicomplete digraphs~\cite{Loc}. Further partial results can be found in~\cite{Match,Path,Arc}, and we refer the reader to the survey of Hartman~\cite{Hartman} for the history of the subject.

Recently, both conjectures were proved in weaker forms in which stable sets are replaced by larger classes of sets. De Paula Silva, Nunes da Silva and Lee~\cite{Silva} proved both inequalities when stable sets are replaced by sets which induce acyclic subdigraphs; partitions into such sets are the \emph{dicolourings} of Neumann-Lara~\cite{NL}. An \emph{acyclic dicolouring} of an oriented graph is a partition of its vertex set such that every class induces an acyclic subdigraph and no cycle alternates between two classes~\cite{BPY}. Liu, Yang and Zhang~\cite{LYZ} proved that every oriented graph $D$ has an acyclic dicolouring with at most $\lambda(D)$ classes, and their manuscript~\cite{LYZ2} concerns the corresponding problem for path packs.

In this paper, we prove Conjectures~\ref{conj:primal} and~\ref{conj:dual}. Both proofs use the same acyclic subdigraph of $D$, which is obtained as follows. We run a depth-first search on $D$ which follows the arcs in their direction and starts a new tree whenever no further vertex can be reached. The tree arcs of the search form a spanning forest $F$ of $D$ in which every tree is directed away from its root; we call $F$ a \emph{search forest} of $D$. An arc $uv$ of $D$ is a \emph{back arc} with respect to $F$ if $v$ is a proper ancestor of $u$ in $F$. An \emph{antichain of $F$} is a set of vertices no two of which are in the ancestor relation of $F$.

\begin{theorem}\label{thm:main}
Let $D$ be a digraph, let $F$ be a search forest of $D$, and let $H$ be the digraph obtained from $D$ by deleting all back arcs with respect to $F$. Then $H$ is acyclic, and for all positive integers $s$ and $k$ we have
\[
\pi_s(D)\le\pi_s(H)\le\alpha_s(D)\qquad\text{and}\qquad\chi_k(D)\le\lambda_k(H)\le\lambda_k(D).
\]
More precisely, the following statements hold.
\begin{enumerate}[label=\textup{(\roman*)}]
\item\label{it:main1} There are $s$ pairwise disjoint stable sets of $D$ which together contain at least $\pi_s(H)$ vertices and each of which is an antichain of $F$.
\item\label{it:main2} There is a proper colouring of $D$ with $k$-norm at most $\lambda_k(H)$ in which every colour class is an antichain of $F$.
\item\label{it:main3} If $D$ is an oriented graph, then the colouring in~\ref{it:main2} is an acyclic dicolouring of $D$, and the stable sets in~\ref{it:main1} form an acyclic dicolouring of the subdigraph of $D$ induced by their union.
\item\label{it:main4} For given $s$ and $k$, the stable sets in~\ref{it:main1} and the colouring in~\ref{it:main2} can be found in polynomial time.
\end{enumerate}
\end{theorem}

\begin{corollary}\label{cor:linial}
Conjectures~\ref{conj:primal} and~\ref{conj:dual} are true.
\end{corollary}

Note that the same digraph $H$ serves all values of $s$ and $k$, although the stable sets and the colourings depend on $s$ and $k$. The difficulty in passing from $H$ to $D$ is that a stable set of $H$ may contain both ends of a back arc. We overcome it by using the path of $F$ between the two ends to bound the number of vertices which have to be removed in order to obtain a stable set of $D$; see Lemma~\ref{lem:key}. The proof of Theorem~\ref{thm:main} is self-contained. Its only tool is the theory of minimum-cost flows, which we use in Lemma~\ref{lem:acyclic} to prove a min--max formula for path partitions of acyclic digraphs due to Herskovics~\cite{Herskovics}. Theorem~\ref{thm:main} has applications to longest paths: in the companion paper~\cite{PartII} we use it to bound the number of stable sets of a digraph whose union meets every longest path.

\subsection{Orthogonal colourings}\label{sec:introorth}

Conjectures~\ref{conj:primal} and~\ref{conj:dual} have stronger versions, which prescribe how the stable sets must meet a given optimal path partition or a given optimal pack. Let $D$ be a digraph with $n$ vertices and let $s$ and $k$ be positive integers. A path partition of $D$ is \emph{$s$-optimal} if its $s$-norm is $\pi_s(D)$. A \emph{partial $s$-colouring} of $D$ is a family of at most $s$ pairwise disjoint stable sets of $D$, and it is \emph{orthogonal} to a path partition $\cP$ if every path $P\in\cP$ meets $\min\{s,|P|\}$ of its sets. The following conjecture of Berge~\cite{Berge} is known as the strong path partition conjecture.

\begin{conjecture}[{\cite{Berge}}]\label{conj:berge}
For every digraph $D$ and every positive integer $s$, every $s$-optimal path partition of $D$ has an orthogonal partial $s$-colouring.
\end{conjecture}

If a partial $s$-colouring is orthogonal to a path partition $\cP$, then its sets cover at least as many vertices as the $s$-norm of $\cP$. Hence Conjecture~\ref{conj:berge} implies Conjecture~\ref{conj:primal}. The results on Conjecture~\ref{conj:primal} for $s\in\{1,2\}$ and $s\ge\lambda(D)-3$ quoted above were in fact proved for Conjecture~\ref{conj:berge}. Similarly, let $1\le k\le n$ and let $\cQ$ be a family of $k$ vertex-disjoint paths of $D$ which together cover $\lambda_k(D)$ vertices. A proper colouring of $D$ is \emph{orthogonal} to $\cQ$ if every colour class $C$ meets $\min\{k,|C|\}$ paths of $\cQ$. The $k$-norm of such a colouring is at most the number of vertices covered by $\cQ$, that is, at most $\lambda_k(D)$. Aharoni, Hartman and Hoffman~\cite{AHH} proposed the following strengthening of Conjecture~\ref{conj:dual}.

\begin{conjecture}[{\cite{AHH}}]\label{conj:ahh}
Let $D$ be a digraph with $n$ vertices and let $1\le k\le n$. Then every family of $k$ vertex-disjoint paths of $D$ which together cover $\lambda_k(D)$ vertices has an orthogonal proper colouring.
\end{conjecture}

Both conjectures are known for acyclic digraphs; see~\cite{AHH,Hartman}. Hartman~\cite{Hartman09} gave a reduction between the corresponding statements for acyclic digraphs and asked whether Conjecture~\ref{conj:berge} implies Conjecture~\ref{conj:ahh} for all digraphs. We answer this question in a precise form.

\begin{theorem}\label{thm:orth}
The following statements are equivalent.
\begin{enumerate}[label=\textup{(\roman*)}]
\item\label{it:or1} Conjecture~\ref{conj:ahh} is true.
\item\label{it:or2} For every digraph $D$ and every positive integer $s$, every $s$-optimal path partition of $D$ in which all paths of order less than $s$ have order $1$ has an orthogonal partial $s$-colouring.
\item\label{it:or3} For every digraph $D$ and every positive integer $s$, every $s$-optimal path partition $\cP$ of $D$ such that the vertex set of every path of $\cP$ of order less than $s$ is a clique of the underlying graph of $D$ has an orthogonal partial $s$-colouring.
\end{enumerate}
In particular, Conjecture~\ref{conj:berge} implies Conjecture~\ref{conj:ahh}, and Conjecture~\ref{conj:ahh} implies Conjecture~\ref{conj:berge} for $s=3$.
\end{theorem}

The last statement holds because a path of order less than $3$ consists of one vertex or of two adjacent vertices. The reduction from~\ref{it:or2} to~\ref{it:or1}, combined with the theorem of Berger and Hartman~\cite{BH2} that Conjecture~\ref{conj:berge} holds for $s=2$, gives the following unconditional result.

\begin{corollary}\label{cor:orth}
Let $D$ be a digraph with $n$ vertices and let $k\ge1$ be an integer with $\lfloor n/3\rfloor\le k\le n$. Then every family of $k$ vertex-disjoint paths of $D$ which together cover $\lambda_k(D)$ vertices has an orthogonal proper colouring with at most two colour classes of size greater than $1$.
\end{corollary}

The constructions in the proof of Theorem~\ref{thm:orth} also relate Conjectures~\ref{conj:primal} and~\ref{conj:dual} directly: each of the two inequalities, if assumed for all digraphs, implies the other; see Proposition~\ref{prop:identities}.

The paper is organised as follows. In Section~\ref{sec:linial} we prove Theorem~\ref{thm:main}. Section~\ref{sec:orth} is devoted to orthogonal colourings and contains the proofs of Theorem~\ref{thm:orth}, Corollary~\ref{cor:orth} and Proposition~\ref{prop:identities}. We conclude with an open problem in Section~\ref{sec:remarks}.

\section{Proof of Linial's conjectures}\label{sec:linial}

\subsection{Search forests and back arcs}

We first recall the depth-first search and fix our terminology. Let $D$ be a digraph. During the search every vertex is \emph{unvisited}, \emph{active} or \emph{finished}, and initially all vertices are unvisited. As long as there is an unvisited vertex, the search chooses one, which becomes a \emph{root}, and \emph{visits} it. To visit a vertex $u$ means the following. The vertex $u$ becomes active. Then the arcs $uv$ leaving $u$ are examined one by one in some order; whenever the head $v$ of the examined arc is still unvisited, $uv$ becomes a \emph{tree arc} and $v$ is visited before the next arc leaving $u$ is examined. When all arcs leaving $u$ have been examined, $u$ becomes finished. The tree arcs form the search forest $F$. For vertices $u$ and $v$, we say that $v$ is a \emph{descendant} of $u$, and $u$ is an \emph{ancestor} of $v$, if $F$ contains a path from $u$ to $v$; they are \emph{proper} if $u\neq v$. At every moment of the search the active vertices are the vertices of a path of $F$ which starts at the current root and ends at the vertex whose arcs are being examined. Moreover, a vertex is a descendant of $u$ if and only if it becomes active while $u$ is active.

\begin{lemma}\label{lem:dfs}
Let $F$ be a search forest of a digraph $D$, and let $H$ be obtained from $D$ by deleting all back arcs with respect to $F$. Then the following statements hold.
\begin{enumerate}[label=\textup{(\alph*)}]
\item\label{it:dfs1} For every arc $uv$ of $H$, the vertex $v$ becomes finished before $u$. In particular, $H$ is acyclic.
\item\label{it:dfs2} Every arc of $F$ is an arc of $H$.
\item\label{it:dfs3} On every cycle of $D$, the vertex which is visited first is a proper ancestor of all other vertices of the cycle.
\end{enumerate}
\end{lemma}

\begin{proof}
\ref{it:dfs1} Let $uv$ be an arc of $D$ and consider the moment at which the search examines $uv$. At this moment $u$ is active. If $v$ is unvisited, then $v$ becomes a descendant of $u$ and is finished before $u$. If $v$ is finished, then again $v$ is finished before $u$. Finally, if $v$ is active, then $v$ lies on the path of $F$ from the root to $u$, so $v$ is a proper ancestor of $u$ and $uv$ is a back arc. Hence every arc of $H$ goes from a vertex to a vertex which is finished earlier, and therefore $H$ has no cycle.

\ref{it:dfs2} If $uv$ is an arc of $F$, then $v$ is a proper descendant of $u$, so $v$ is not an ancestor of $u$.

\ref{it:dfs3} Let $C=c_0c_1\cdots c_{p-1}c_0$ be a cycle of $D$, where $c_0$ is the vertex of $C$ which is visited first. We show by induction on $j$ that $c_j$ is a descendant of $c_0$ for every $j\in\{0,\dots,p-1\}$. This is clear for $j=0$. Let $j\ge1$ and suppose that $c_{j-1}$ is a descendant of $c_0$. Then $c_{j-1}$ becomes finished while $c_0$ is still active or at the moment when $c_0$ becomes finished. Before that, the search examines the arc $c_{j-1}c_j$, and after this examination $c_j$ is not unvisited. On the other hand, $c_j$ is unvisited when $c_0$ becomes active. Hence $c_j$ becomes active while $c_0$ is active, that is, $c_j$ is a descendant of $c_0$.
\end{proof}

Depth-first search has been used before to colour digraphs; see Tuza~\cite{Tuza}. Part~\ref{it:dfs3} of Lemma~\ref{lem:dfs} is the argument of Liu, Yang and Zhang~\cite[Lemma~3.3]{LYZ} for acyclic dicolourings.

A search forest can be chosen so that it contains a prescribed path. We use this in Section~\ref{sec:orth}.

\begin{lemma}\label{lem:along}
For every path $P$ of a digraph $D$ there is a search forest of $D$ which contains $P$.
\end{lemma}

\begin{proof}
Let $P=v_1v_2\cdots v_p$. Run a search on $D$ whose first root is $v_1$ and which, for every $i<p$, examines the arc $v_iv_{i+1}$ before all other arcs leaving $v_i$. When $v_i$ becomes active, the only visited vertices are $v_1,\dots,v_i$, so $v_{i+1}$ is unvisited and $v_iv_{i+1}$ becomes a tree arc. Thus $P$ is a path of the search forest.
\end{proof}

\subsection{From stable-cut pairs to stable sets}

The following notion is due to Herskovics~\cite{Herskovics}.

\begin{definition}\label{def:cut}
Let $G$ be an acyclic digraph. A \emph{stable-cut pair} of $G$ is a pair $(X,T)$ of disjoint subsets of $V(G)$ such that every path of $G$ whose ends are two distinct vertices of $X$ has an internal vertex in $T$.
\end{definition}

If $(X,T)$ is a stable-cut pair of $G$, then $X$ is a stable set of $G$, because an arc between two vertices of $X$ would be a path with no internal vertex. However, $X$ need not be an antichain of the reachability order of $G$. The next lemma is the main step of the proof of Theorem~\ref{thm:main}. It shows that in the digraph $H$ of Theorem~\ref{thm:main} we can pass from $X$ to a stable set of $D$ by removing at most $|T|$ vertices.

\begin{lemma}\label{lem:key}
Let $D$, $F$ and $H$ be as in Theorem~\ref{thm:main}, and let $(X,T)$ be a stable-cut pair of $H$. Let $\low(X)$ be the set of all vertices of $X$ which have no proper descendant in $X$. Then $\low(X)$ is a stable set of $D$ and an antichain of $F$, and
\[
\lvert\low(X)\rvert\ge|X|-|T| .
\]
\end{lemma}

\begin{proof}
By definition, no vertex of $\low(X)$ is a proper ancestor of another vertex of $\low(X)$, so $\low(X)$ is an antichain of $F$. Consequently, no back arc joins two vertices of $\low(X)$. Since every arc of $D$ is an arc of $H$ or a back arc, and since $X$ is stable in $H$, the set $\low(X)$ is stable in $D$.

It remains to show that $|X\setminus\low(X)|\le|T|$. Let $v\in X\setminus\low(X)$, and choose a proper descendant $u$ of $v$ with $u\in X$. Let $P_v$ be the path of $F$ from $v$ to $u$. By Lemma~\ref{lem:dfs}\ref{it:dfs2}, $P_v$ is a path of $H$, and its ends are distinct vertices of $X$. Hence $P_v$ has an internal vertex in $T$, and we let $\varphi(v)$ be the first vertex of $T$ on $P_v$. We claim that no vertex of $X$ lies on $P_v$ strictly between $v$ and $\varphi(v)$. Indeed, if $w$ were such a vertex, then the subpath of $P_v$ from $v$ to $w$ would be a path of $H$ whose ends are distinct vertices of $X$, so it would have an internal vertex in $T$, and this vertex would precede $\varphi(v)$ on $P_v$, a contradiction. Since the vertices of $P_v$ between $v$ and $\varphi(v)$ are precisely the proper ancestors of $\varphi(v)$ which are descendants of $v$, the claim shows that $v$ is the proper ancestor of $\varphi(v)$ in $X$ which is closest to $\varphi(v)$. In particular, $v$ is determined by $\varphi(v)$. Thus $\varphi$ is an injective map from $X\setminus\low(X)$ to $T$, and the lemma follows.
\end{proof}

\subsection{Path partitions of acyclic digraphs}

We need a min--max formula for $\pi_s$ in acyclic digraphs and the relation between the numbers $\pi_s$ and $\lambda_k$. The first is the acyclic case of a theorem of Herskovics~\cite[Theorem~2.9]{Herskovics}, and the second is the conjugacy theorem for paths in acyclic digraphs; see~\cite[Theorem~3.15]{Hartman}. We give a common proof by network flows, which makes the paper self-contained and shows how the sets in question can be computed. We start with an identity which holds for all digraphs.

\begin{lemma}\label{lem:saving}
Let $G$ be a digraph with $n$ vertices and let $s\ge0$ be an integer. Then
\[
n-\pi_s(G)=\max\{\lambda_j(G)-sj : 0\le j\le n\}.
\]
\end{lemma}

\begin{proof}
Let $\cP$ be a path partition of $G$, and let $j$ be the number of paths of $\cP$ of order greater than $s$. These paths form a $j$-pack, so they cover at most $\lambda_j(G)$ vertices. Since the $s$-norm of $\cP$ is $n-\sum(|P|-s)$, where the sum is over the paths $P\in\cP$ of order greater than $s$, it is at least $n-(\lambda_j(G)-sj)$. Conversely, let $0\le j\le n$, and take a $j$-pack which covers $\lambda_j(G)$ vertices. Adding the uncovered vertices as paths of order $1$, we obtain a path partition $\cP$. Every path $P$ of the pack contributes $\min\{s,|P|\}\le s$ to the $s$-norm of $\cP$, so the $s$-norm of $\cP$ is at most $sj+n-\lambda_j(G)$.
\end{proof}

\begin{lemma}\label{lem:acyclic}
Let $G$ be an acyclic digraph with $n$ vertices, and let $\delta_i=\lambda_i(G)-\lambda_{i-1}(G)$ for every integer $i\ge1$. Then the following statements hold.
\begin{enumerate}[label=\textup{(\alph*)}]
\item\label{it:ac1} $\delta_1\ge\delta_2\ge\dots\ge0$.
\item\label{it:ac2} For every integer $s\ge0$, we have $n-\pi_s(G)=\sum_{i\ge1}\max\{\delta_i-s,0\}$.
\item\label{it:ac3} For every positive integer $s$ there are stable-cut pairs $(X_1,T_1),\dots,(X_s,T_s)$ of $G$ such that $X_1,\dots,X_s$ are pairwise disjoint and
\[
\sum_{i=1}^{s}\bigl(|X_i|-|T_i|\bigr)=\pi_s(G).
\]
\end{enumerate}
\end{lemma}

Statements~\ref{it:ac1} and~\ref{it:ac2} say that, after removing the terms equal to zero, the sequences $(\lambda_i(G)-\lambda_{i-1}(G))_{i\ge1}$ and $(\pi_s(G)-\pi_{s-1}(G))_{s\ge1}$ are conjugate partitions of $n$. In~\ref{it:ac3} the sets $T_1,\dots,T_s$ need not be disjoint, and $T_i$ may meet $X_j$ for $j\neq i$. The sum in~\ref{it:ac3} cannot exceed $\pi_s(G)$ for any such family of stable-cut pairs. Indeed, if $P$ is a path of a path partition $\cP$ of $G$, then between any two vertices of $X_i$ on $P$ there is a vertex of $T_i$, so $|V(P)\cap X_i|-|V(P)\cap T_i|\le1$, and summing over $i$ gives $\sum_i(|V(P)\cap X_i|-|V(P)\cap T_i|)\le\min\{s,|P|\}$ because the sets $X_i$ are disjoint. We do not need this inequality.

\begin{proof}[Proof of Lemma~\ref{lem:acyclic}]
We use the following network $N$. Its nodes are two nodes $o$ and $z$ and two nodes $v^-$ and $v^+$ for every vertex $v$ of $G$. Its arcs are the \emph{split arcs} $v^-v^+$ for $v\in V(G)$, which have capacity $1$ and cost $-1$, and the arcs $ov^-$ and $v^+z$ for $v\in V(G)$, the arcs $u^+v^-$ for all arcs $uv$ of $G$, and the arc $oz$, which have infinite capacity and cost $0$. Since $G$ is acyclic, $N$ is acyclic. We use the following standard facts on flows and circulations in networks with integral capacities and costs; see, for example,~\cite[Chapter~9]{AMO}. For a flow or circulation $f$, the \emph{residual network} contains the arc $xy$ with its cost $c(xy)$ whenever $f(xy)$ is smaller than the capacity of $xy$, and the reversed arc $yx$ with cost $-c(xy)$ whenever $f(xy)>0$.
\begin{itemize}[nosep]
\item If the value of a flow is an integer, then among the flows of this value there is an integral one of minimum cost. The same holds for circulations.
\item A flow has minimum cost among the flows of the same value if and only if its residual network has no cycle of negative cost, and the same holds for circulations. In this case there is an integer-valued function $p$ on the nodes such that $c(xy)+p(x)-p(y)\ge0$ for every arc $xy$ of the residual network, where $c(xy)$ denotes the cost of $xy$ in the residual network.
\end{itemize}

\emph{Flows and packs.} Let $j\ge0$ be an integer, and let $f$ be an integral flow from $o$ to $z$ of value $j$. Since $N$ is acyclic, $f$ is the sum of $j$ paths from $o$ to $z$. Each of them is the arc $oz$ or has the form $o,v_1^-,v_1^+,v_2^-,\dots,v_t^+,z$ for a path $v_1v_2\cdots v_t$ of $G$, and since the split arcs have capacity $1$, the paths of $G$ obtained in this way are vertex-disjoint. Hence they form a $j$-pack, and the cost of $f$ is minus the number of vertices covered by this pack. Conversely, every $j$-pack arises in this way. Therefore the minimum cost of an integral flow of value $j$ is $-\lambda_j(G)$, and by the first fact this is the minimum cost $\varphi(j)$ of a flow of value $j$.

\emph{Proof of \ref{it:ac1} and \ref{it:ac2}.} Let $j\ge1$. The average of a flow of value $j-1$ and a flow of value $j+1$ is a flow of value $j$, so $2\varphi(j)\le\varphi(j-1)+\varphi(j+1)$, that is, $2\lambda_j(G)\ge\lambda_{j-1}(G)+\lambda_{j+1}(G)$. Thus $\delta_j\ge\delta_{j+1}$, and $\delta_j\ge0$ because every $(j-1)$-pack is a $j$-pack. This proves~\ref{it:ac1}. By Lemma~\ref{lem:saving}, $n-\pi_s(G)$ is the maximum of the sums $\sum_{i=1}^{j}(\delta_i-s)$ over $0\le j\le n$. Since the numbers $\delta_i-s$ are nonincreasing in $i$, this maximum is the sum of the positive ones among the numbers $\delta_1-s,\dots,\delta_n-s$. Moreover, $\delta_i=0$ for $i>n$, because $\lambda_i(G)=n$ for $i\ge n$. This proves~\ref{it:ac2}.

\emph{Proof of \ref{it:ac3}.} Let $s\ge1$, and let $N_s$ be obtained from $N$ by adding the arc $zo$ with infinite capacity and cost $s$. An integral circulation of $N_s$ with $j$ units on the arc $zo$ consists of these $j$ units and an integral flow of value $j$ in $N$, so its cost is at least $sj-\lambda_j(G)$, with equality for a suitable circulation. By Lemma~\ref{lem:saving} and the first fact, the minimum cost of a circulation of $N_s$ is $\pi_s(G)-n$. Let $f$ be an integral circulation of minimum cost, and let $p$ be as in the second fact. Since adding a constant to $p$ does not change the differences $p(x)-p(y)$, we may assume that $p(z)=0$. For an arc $xy$ of $N_s$ with cost $c(xy)$, let $c_p(xy)=c(xy)+p(x)-p(y)$. The choice of $p$ means that $c_p(xy)\ge0$ if $f(xy)$ is smaller than the capacity of $xy$, and $c_p(xy)\le0$ if $f(xy)>0$. In particular, $c_p(xy)\ge0$ for every arc $xy$ of infinite capacity, with equality if $f(xy)>0$.

For a vertex $v$ of $G$, let $a_v=p(v^-)$ and $b_v=p(v^+)$. Applying the last remark to the arcs $ov^-$, $v^+z$, $u^+v^-$, $oz$ and $zo$, we obtain
\[
a_v\le p(o),\qquad b_v\ge0,\qquad b_u\ge a_v\ \text{ for every arc } uv \text{ of } G,\qquad 0\le p(o)\le s .
\]
Let $r_v=c_p(v^-v^+)=a_v-b_v-1$. If $r_v<0$, then $f(v^-v^+)=1$, and if $r_v>0$, then $f(v^-v^+)=0$. Since $f$ is a circulation, its cost does not change if every cost $c(xy)$ is replaced by $c_p(xy)$. The arcs of infinite capacity then contribute $0$, and the split arc of $v$ contributes $\min\{r_v,0\}$. Hence $\pi_s(G)-n=\sum_{v}\min\{r_v,0\}$, that is,
\[
\pi_s(G)=\sum_{v\in V(G)}\min\{1,a_v-b_v\}.
\]

We claim that $0\le a_v\le s$ and $0\le b_v\le s$ for every vertex $v$. We already know that $a_v\le p(o)\le s$ and $b_v\ge0$. If $f(v^-v^+)=0$, then $r_v\ge0$, so $a_v\ge b_v+1\ge1$ and $b_v\le a_v-1<s$. If $f(v^-v^+)=1$, then some arc entering $v^-$ carries flow, so it has $c_p=0$, which gives $a_v=p(o)\ge0$ or $a_v=b_u\ge0$ for some $u$; similarly some arc leaving $v^+$ carries flow, which gives $b_v=p(z)=0$ or $b_v=a_w\le s$ for some $w$.

For $1\le i\le s$, let
\[
X_i=\{v\in V(G) : a_v=i>b_v\}\qquad\text{and}\qquad T_i=\{v\in V(G) : a_v<i\le b_v\}.
\]
The sets $X_1,\dots,X_s$ are pairwise disjoint, and $X_i\cap T_i=\emptyset$. We show that $(X_i,T_i)$ is a stable-cut pair of $G$. Let $v_0v_1\cdots v_t$ be a path of $G$ whose ends $v_0$ and $v_t$ are distinct vertices of $X_i$. Then $b_{v_0}<i$ and $b_{v_{t-1}}\ge a_{v_t}=i$. Hence $t\ge2$, and there is a smallest index $j\in\{1,\dots,t-1\}$ with $b_{v_j}\ge i$. For this $j$ we have $a_{v_j}\le b_{v_{j-1}}<i\le b_{v_j}$, so the internal vertex $v_j$ belongs to $T_i$.

Finally, we count the contribution of every vertex $v$ to $\sum_{i}(|X_i|-|T_i|)$. If $a_v>b_v$, then $1\le a_v\le s$, so $v$ belongs to $X_{a_v}$ and to none of the sets $T_i$, and its contribution is $1=\min\{1,a_v-b_v\}$. If $a_v\le b_v$, then $v$ belongs to none of the sets $X_i$ and to exactly $b_v-a_v$ of the sets $T_i$, namely to those with $a_v<i\le b_v$, and its contribution is $a_v-b_v=\min\{1,a_v-b_v\}$. Therefore $\sum_{i=1}^{s}(|X_i|-|T_i|)=\sum_{v}\min\{1,a_v-b_v\}=\pi_s(G)$.
\end{proof}

We use parts~\ref{it:ac1} and~\ref{it:ac2} of Lemma~\ref{lem:acyclic} in the following form.

\begin{lemma}\label{lem:dualformula}
Let $G$ be an acyclic digraph with $n$ vertices, let $k$ be a positive integer, and let $\delta_k=\lambda_k(G)-\lambda_{k-1}(G)$. Then
\[
\lambda_k(G)=k\delta_k+n-\pi_{\delta_k}(G)\qquad\text{and}\qquad\lambda_k(G)\le ks+n-\pi_s(G)\ \text{ for every integer } s\ge0 .
\]
\end{lemma}

\begin{proof}
Let $\delta_i$ be as in Lemma~\ref{lem:acyclic}. Since $\lambda_0(G)=0$, we have $\lambda_k(G)=\sum_{i=1}^{k}\delta_i$. Let $s\ge0$ be an integer. For every $i$ we have $s+\max\{\delta_i-s,0\}\ge\delta_i$, and therefore, by Lemma~\ref{lem:acyclic}\ref{it:ac2},
\[
ks+n-\pi_s(G)=ks+\sum_{i\ge1}\max\{\delta_i-s,0\}\ge\sum_{i=1}^{k}\bigl(s+\max\{\delta_i-s,0\}\bigr)\ge\sum_{i=1}^{k}\delta_i=\lambda_k(G).
\]
Now let $s=\delta_k$. Since the sequence $(\delta_i)$ is nonincreasing, we have $\delta_i\ge s$ for $i\le k$ and $\delta_i\le s$ for $i>k$. Hence $s+\max\{\delta_i-s,0\}=\delta_i$ for $i\le k$ and $\max\{\delta_i-s,0\}=0$ for $i>k$, so both inequalities above are equalities.
\end{proof}

\subsection{Proof of Theorem~\ref{thm:main}}

\begin{proof}[Proof of Theorem~\ref{thm:main}]
By Lemma~\ref{lem:dfs}\ref{it:dfs1}, $H$ is acyclic. Since $H$ is a spanning subdigraph of $D$, every path partition of $H$ is a path partition of $D$ and every $k$-pack of $H$ is a $k$-pack of $D$. Hence $\pi_s(D)\le\pi_s(H)$ and $\lambda_k(H)\le\lambda_k(D)$. The inequalities $\pi_s(H)\le\alpha_s(D)$ and $\chi_k(D)\le\lambda_k(H)$ follow from~\ref{it:main1} and~\ref{it:main2}, respectively, so it suffices to prove~\ref{it:main1}--\ref{it:main4}. Let $n=|V(D)|$.

\ref{it:main1} By Lemma~\ref{lem:acyclic}\ref{it:ac3}, applied to $H$, there are stable-cut pairs $(X_1,T_1),\dots,(X_s,T_s)$ of $H$ such that $X_1,\dots,X_s$ are pairwise disjoint and $\sum_{i=1}^{s}(|X_i|-|T_i|)=\pi_s(H)$. By Lemma~\ref{lem:key}, the sets $\low(X_1),\dots,\low(X_s)$ are stable sets of $D$ and antichains of $F$. They are pairwise disjoint, since $\low(X_i)\subseteq X_i$, and
\[
\sum_{i=1}^{s}\lvert\low(X_i)\rvert\ge\sum_{i=1}^{s}\bigl(|X_i|-|T_i|\bigr)=\pi_s(H).
\]

\ref{it:main2} By Lemma~\ref{lem:dualformula}, there is an integer $s$ with $0\le s\le n$ such that $ks+n-\pi_s(H)=\lambda_k(H)$, namely $s=\lambda_k(H)-\lambda_{k-1}(H)$. If $s=0$, then $\lambda_k(H)=n$, since $\pi_0(H)=0$, and the colouring of $D$ in which every colour class consists of a single vertex has $k$-norm $n$. Suppose that $s\ge1$, and let $S_1,\dots,S_s$ be the stable sets given by~\ref{it:main1}. Consider the proper colouring of $D$ whose colour classes are the nonempty sets among $S_1,\dots,S_s$ together with the sets $\{v\}$ for all vertices $v$ outside $S_1\cup\dots\cup S_s$. Each set $S_i$ contributes at most $k$ to the $k$-norm of this colouring, and the remaining colour classes contribute $1$ each. Since $S_1\cup\dots\cup S_s$ contains at least $\pi_s(H)$ vertices, the $k$-norm of the colouring is at most $ks+n-\pi_s(H)=\lambda_k(H)$. Every colour class is an antichain of $F$, since this is trivially true for sets with one vertex.

\ref{it:main3} Suppose that $D$ is an oriented graph. Let $S_1,\dots,S_t$ be pairwise disjoint stable sets of $D$ which are antichains of $F$, and let $C$ be a cycle of $D$ all of whose vertices lie in $S_1\cup\dots\cup S_t$. By Lemma~\ref{lem:dfs}\ref{it:dfs3}, some vertex $v$ of $C$ is a proper ancestor of all other vertices of $C$. Since the set $S_i$ containing $v$ is an antichain of $F$, it contains no other vertex of $C$. Hence $C$ is not contained in one of the sets, and $C$ does not alternate between two of them, because a cycle of an oriented graph has at least three vertices and such an alternating cycle would have at least two vertices in each of the two sets. Thus $S_1,\dots,S_t$ form an acyclic dicolouring of $D[S_1\cup\dots\cup S_t]$. This applies to the stable sets in~\ref{it:main1} and to the colour classes in~\ref{it:main2}.

\ref{it:main4} A search forest $F$ and the digraph $H$ can be found in linear time. Let $s\ge1$, and consider the network $N_s$ in the proof of Lemma~\ref{lem:acyclic} for $G=H$. Starting from the circulation which is zero on all arcs, we repeatedly find a cycle of negative cost in the residual network and send one unit of flow around it. Such a cycle, or a function $p$ as in the proof of Lemma~\ref{lem:acyclic} if there is no such cycle, can be found by the Bellman--Ford algorithm. The cost of the circulation is an integer between $-n$ and $0$ and decreases in every step, so there are at most $n$ steps. The sets $X_i$ and $T_i$ are defined directly in terms of $p$, and the sets $\low(X_i)$ are then found by inspecting $F$. This gives the stable sets in~\ref{it:main1} in polynomial time, together with the number $\pi_s(H)$. For~\ref{it:main2} we compute $\pi_s(H)$ for $0\le s\le n$ and choose $s$ so that $ks+n-\pi_s(H)$ is minimum. By Lemma~\ref{lem:dualformula}, this minimum is $\lambda_k(H)$, and the colouring is obtained from the stable sets in~\ref{it:main1} for this value of $s$.
\end{proof}

\begin{proof}[Proof of Corollary~\ref{cor:linial}]
Every digraph has a search forest, so the corollary follows from the inequalities of Theorem~\ref{thm:main}.
\end{proof}

\section{Orthogonal colourings}\label{sec:orth}

In this section we prove Theorem~\ref{thm:orth} and Corollary~\ref{cor:orth}. We use the notions of Section~\ref{sec:introorth}, and we first restate the two orthogonality conditions in a convenient form. Let $D$ be a digraph and let $s$ and $k$ be positive integers. A path $P$ meets at most $\min\{s,|P|\}$ sets of a partial $s$-colouring. Hence a partial $s$-colouring is orthogonal to a path partition $\cP$ if and only if every path of $\cP$ with at least $s$ vertices meets $s$ of its sets, and the vertices of every path of $\cP$ with fewer than $s$ vertices lie in pairwise distinct sets. Similarly, a proper colouring is orthogonal to a family $\cQ$ of $k$ vertex-disjoint paths if and only if every colour class with at least $k$ vertices meets all paths of $\cQ$, and the vertices of every colour class with fewer than $k$ vertices lie on pairwise distinct paths of $\cQ$. In particular, if $\cQ$ covers all vertices of $D$, then the proper colouring in which every colour class has one vertex is orthogonal to $\cQ$. For a family $\cQ$ of vertex-disjoint paths we write $\|\cQ\|$ for the number of vertices which it covers.

\subsection{Adding a prefix to each path}\label{sec:prefix}

Let $D$ be a digraph with $n$ vertices and let $k$ and $s$ be positive integers. We denote by $\ext{D}$ the digraph obtained from $D$ by adding $k$ pairwise disjoint transitive tournaments $W_1,\dots,W_k$ of order $s$ and all arcs from $W_1\cup\dots\cup W_k$ to $V(D)$; there are no arcs between different tournaments. The digraph $\ext{D}$ depends on $k$ and $s$, which will always be clear from the context, and it has $N=n+ks$ vertices. Every path of $\ext{D}$ consists of a path of one of the tournaments followed by a path of $D$, where either part may be empty; in particular, it has at most $s$ vertices outside $D$.

Let $k\le n$ and let $\cQ=\{P_1,\dots,P_k\}$ be a family of $k$ vertex-disjoint paths of $D$. We denote by $\ext{\cQ}$ the path partition of $\ext{D}$ which consists of the paths $H_iP_i$ for $1\le i\le k$, where $H_i$ is the Hamilton path of $W_i$, and of the paths of order $1$ formed by the vertices of $D$ which are not covered by $\cQ$. Each path $H_iP_i$ has more than $s$ vertices, so the $s$-norm of $\ext{\cQ}$ is $ks+n-\|\cQ\|=N-\|\cQ\|$.

\begin{lemma}\label{lem:prefix}
Let $D$ be a digraph with $n$ vertices and let $k$ and $s$ be positive integers with $k\le n$. Suppose that
\[
\lambda_j(D)\le\lambda_k(D)+s(j-k)\qquad\text{for every integer $j$ with $k<j\le n$.}
\]
Then $\pi_s(\ext{D})=N-\lambda_k(D)$, and $\ext{\cQ}$ is an $s$-optimal path partition of $\ext{D}$ for every family $\cQ$ of $k$ vertex-disjoint paths of $D$ with $\|\cQ\|=\lambda_k(D)$. Moreover, the hypothesis holds if $D$ does not contain $k+1$ vertex-disjoint paths of order $s+1$, and in particular if $(k+1)(s+1)>n$.
\end{lemma}

\begin{proof}
Let $\cP$ be a path partition of $\ext{D}$, and let $P_1,\dots,P_j$ be its paths of order greater than $s$. The $s$-norm of $\cP$ is $N-\sum_{i=1}^{j}(|P_i|-s)$. Each $P_i$ has at most $s$ vertices outside $D$, so its vertices in $D$ form a nonempty path $P_i'$ of $D$. The paths $P_1',\dots,P_j'$ are vertex-disjoint, so $j\le n$ and $\sum_i|P_i'|\le\lambda_j(D)$. Moreover, the paths $P_1,\dots,P_j$ together have at most $\min\{j,k\}s$ vertices outside $D$. Hence
\[
\sum_{i=1}^{j}(|P_i|-s)\le\lambda_j(D)+\min\{j,k\}s-js .
\]
If $j\le k$, the right-hand side is $\lambda_j(D)\le\lambda_k(D)$. If $j>k$, it is $\lambda_j(D)-s(j-k)\le\lambda_k(D)$ by the hypothesis. Thus the $s$-norm of every path partition of $\ext{D}$ is at least $N-\lambda_k(D)$. There is a family $\cQ$ of exactly $k$ vertex-disjoint paths of $D$ with $\|\cQ\|=\lambda_k(D)$. Indeed, if a $k$-pack which covers $\lambda_k(D)$ vertices has fewer than $k$ paths, then it covers all vertices of $D$, and since $k\le n$ we can split some of its paths to obtain exactly $k$ paths. For every such family, the $s$-norm of $\ext{\cQ}$ is $N-\lambda_k(D)$. This proves the first two statements.

Suppose now that $D$ does not contain $k+1$ vertex-disjoint paths of order $s+1$, and let $k<j\le n$. Take a $j$-pack of $D$ which covers $\lambda_j(D)$ vertices. As long as the pack has more than $k$ paths, at most $k$ of them have more than $s$ vertices, and we delete a path with at most $s$ vertices. We delete at most $j-k$ paths and obtain a $k$-pack which covers at least $\lambda_j(D)-s(j-k)$ vertices. Hence $\lambda_k(D)\ge\lambda_j(D)-s(j-k)$. Finally, $k+1$ vertex-disjoint paths of order $s+1$ cover $(k+1)(s+1)$ vertices.
\end{proof}

The next lemma shows how an orthogonal partial colouring of $\ext{\cQ}$ gives a colouring of $D$ which is orthogonal to $\cQ$. Note that it does not require $\cQ$ to cover $\lambda_k(D)$ vertices.

\begin{lemma}\label{lem:restrict}
Let $D$ be a digraph with $n$ vertices, let $k$ and $s$ be positive integers with $k\le n$, and let $\cQ$ be a family of $k$ vertex-disjoint paths of $D$. Suppose that $\cC$ is a partial $s$-colouring of $\ext{D}$ which is orthogonal to $\ext{\cQ}$. Then the sets of $\cC$ which are contained in $V(D)$, together with the sets $\{v\}$ for all vertices $v$ of $D$ which lie in no set of $\cC$, form a proper colouring of $D$ which is orthogonal to $\cQ$ and has at most $s$ colour classes with more than one vertex.
\end{lemma}

\begin{proof}
Every vertex of $\ext{D}$ outside $D$ is adjacent to every vertex of $D$. Hence every set of $\cC$ is contained in $V(D)$ or disjoint from $V(D)$. Let $\cC_D$ be the family of the sets of $\cC$ which are contained in $V(D)$; they are stable sets of $D$. Let $\cQ=\{P_1,\dots,P_k\}$. Each path $H_iP_i$ of $\ext{\cQ}$ has more than $s$ vertices, so it meets $s$ sets of $\cC$, that is, all sets of $\cC$. A set of $\cC_D$ can meet $H_iP_i$ only in $P_i$. Hence every set of $\cC_D$ meets all $k$ paths of $\cQ$. Let $v$ be a vertex of $D$ which lies in no set of $\cC$. If $v$ were not covered by $\cQ$, then $v$ would form a path of $\ext{\cQ}$, and this path would meet a set of $\cC$, which is not the case. Hence $v$ lies on a path of $\cQ$, and the colour class $\{v\}$ meets one path of $\cQ$. Thus the colouring is orthogonal to $\cQ$, and its colour classes with more than one vertex belong to $\cC_D$.
\end{proof}

\subsection{Proof of Theorem~\ref{thm:orth}}

\begin{proof}[Proof of Theorem~\ref{thm:orth}]
We prove that~\ref{it:or2} implies~\ref{it:or1}, that~\ref{it:or1} implies~\ref{it:or3}, and that~\ref{it:or3} implies~\ref{it:or2}. The last implication is clear, because a single vertex is a clique.

\emph{\ref{it:or2} implies \ref{it:or1}.} Assume~\ref{it:or2}. Let $D$ be a digraph with $n$ vertices, let $1\le k\le n$, and let $\cQ$ be a family of $k$ vertex-disjoint paths of $D$ with $\|\cQ\|=\lambda_k(D)$. If $\cQ$ covers all vertices of $D$, then the colouring in which every colour class has one vertex is orthogonal to $\cQ$. Suppose that $\cQ$ does not cover all vertices. Then $k<n$, and we let $s=\lfloor n/(k+1)\rfloor$. Thus $s\ge1$ and $(k+1)(s+1)>n$. By Lemma~\ref{lem:prefix}, $\ext{\cQ}$ is an $s$-optimal path partition of $\ext{D}$. Every path of $\ext{\cQ}$ has more than $s$ vertices or exactly one vertex. By~\ref{it:or2}, $\ext{\cQ}$ has an orthogonal partial $s$-colouring, and Lemma~\ref{lem:restrict} gives a proper colouring of $D$ which is orthogonal to $\cQ$.

\emph{\ref{it:or1} implies \ref{it:or3}.} Assume~\ref{it:or1}. Let $D$ be a digraph with $n$ vertices, let $s$ be a positive integer, and let $\cP$ be an $s$-optimal path partition of $D$ such that the vertex set of every path of $\cP$ of order less than $s$ is a clique of the underlying graph of $D$. We call the paths of $\cP$ with at least $s$ vertices \emph{long} and the other paths \emph{short}. The vertices of a short path are pairwise adjacent, so they lie in pairwise distinct sets of every partial colouring which contains all of them. Let $q$ be the number of long paths. We distinguish three cases.

\emph{Case 1: $q=0$.} Then the $s$-norm of $\cP$ is $n$, so $\pi_s(D)=n$. If $D$ contained a path with more than $s$ vertices, then this path and the remaining vertices, taken as paths of order $1$, would form a path partition with $s$-norm less than $n$. Hence $\lambda(D)\le s$, and $D$ has a proper colouring with at most $s$ colour classes by the Gallai--Hasse--Roy--Vitaver theorem. This colouring is a partial $s$-colouring which contains all vertices, so it is orthogonal to $\cP$.

\emph{Case 2: $q=1$.} Let $P_0$ be the long path of $\cP$. Then $\pi_s(D)=s+n-|P_0|$, and $P_0$ is a longest path of $D$, since a longer path together with the remaining vertices would form a path partition with smaller $s$-norm. By Lemma~\ref{lem:along}, there is a search forest $F$ of $D$ which contains $P_0$. Let $H$ be as in Theorem~\ref{thm:main}. By Theorem~\ref{thm:main}\ref{it:main1}, there are $s$ pairwise disjoint stable sets of $D$ which are antichains of $F$ and together contain at least $\pi_s(H)\ge\pi_s(D)=n-|P_0|+s$ vertices. Each of them contains at most one vertex of $P_0$. Hence each of them contains exactly one vertex of $P_0$, and together they contain all vertices outside $P_0$. Thus $P_0$ meets all $s$ sets, and all vertices of the short paths lie in these sets. Therefore the $s$ sets form a partial $s$-colouring which is orthogonal to $\cP$.

\emph{Case 3: $q\ge2$.} Let $P_1,\dots,P_q$ be the long paths of $\cP$. Since the $s$-norm of $\cP$ is $\pi_s(D)$, we have
\[
\sum_{i=1}^{q}|P_i|=n-\pi_s(D)+qs .
\]
Let $M$ be the digraph whose vertex set is the union of $s$ pairwise disjoint sets $U_i=\{x_i,x_i'\}$, where $1\le i\le s$, and whose arcs are all pairs $uv$ with $u\in U_i$ and $v\in U_j$ for some $i<j$. Let $D'$ be the disjoint union of $D$ and $M$, and let $X=x_1x_2\cdots x_s$, which is a path of $M$. We claim that the family $\cQ=\{P_1,\dots,P_q,X\}$ covers $\lambda_{q+1}(D')$ vertices of $D'$. Indeed, $\|\cQ\|=n-\pi_s(D)+(q+1)s$. On the other hand, consider a $(q+1)$-pack of $D'$ which has $j$ paths in $D$. By Lemma~\ref{lem:saving}, these $j$ paths cover at most $\lambda_j(D)\le n-\pi_s(D)+sj$ vertices. The remaining at most $q+1-j$ paths are paths of $M$, which have at most $s$ vertices each. Hence the pack covers at most $n-\pi_s(D)+(q+1)s$ vertices.

By~\ref{it:or1}, applied to $D'$ with $k=q+1$, there is a proper colouring $\cC$ of $D'$ which is orthogonal to $\cQ$. Let $C$ be a colour class of $\cC$ which contains a vertex not covered by $\cQ$. Then $C$ meets fewer than $|C|$ paths of $\cQ$. By orthogonality, $C$ has at least $q+1$ vertices and meets all paths of $\cQ$. We apply this to the colour class $C_i$ which contains $x_i'$, where $1\le i\le s$. The class $C_i$ meets $X$. Since $x_i'$ is adjacent to all vertices of $M$ outside $U_i$, the only vertex of $X$ which can belong to $C_i$ is $x_i$. Hence $x_i\in C_i$. It follows that $C_1,\dots,C_s$ are pairwise distinct and that every colour class which meets $X$ is one of them. Each $C_i$ meets all long paths. Finally, let $v$ be a vertex of a short path of $\cP$. Then $v$ is not covered by $\cQ$, so the colour class which contains $v$ meets $X$ and is therefore one of $C_1,\dots,C_s$. Consequently, the sets $C_1\cap V(D),\dots,C_s\cap V(D)$ form a partial $s$-colouring of $D$ such that every long path meets all $s$ sets and all vertices of the short paths lie in these sets. This partial $s$-colouring is orthogonal to $\cP$.

This proves the equivalence of~\ref{it:or1},~\ref{it:or2} and~\ref{it:or3}. Since~\ref{it:or2} is a special case of Conjecture~\ref{conj:berge}, Conjecture~\ref{conj:berge} implies Conjecture~\ref{conj:ahh}. For $s=3$, every path with fewer than $s$ vertices consists of one vertex or of two adjacent vertices, so the case $s=3$ of~\ref{it:or3} is the case $s=3$ of Conjecture~\ref{conj:berge}. Hence Conjecture~\ref{conj:ahh} implies Conjecture~\ref{conj:berge} for $s=3$.
\end{proof}

\begin{remark}\label{rem:oracle}
The digraphs used in the proof of Theorem~\ref{thm:orth} have at most twice as many vertices as $D$. Indeed, in the first reduction $ks<n$, so $\ext{D}$ has fewer than $2n$ vertices, and in Case~3 of the second reduction $2s\le qs\le n$, so $D'$ has at most $2n$ vertices. Cases~1 and~2 do not use~\ref{it:or1}.

The first reduction also works in the oracle formulation of~\cite{Hartman09}. Suppose that we are given a procedure which, for a path partition of a digraph and a positive integer $s$, returns an orthogonal partial $s$-colouring or a path partition with smaller $s$-norm. Let $\cQ$ be an arbitrary family of $k$ vertex-disjoint paths of $D$, where $k<n$, and let $s=\lfloor n/(k+1)\rfloor$. We apply the procedure to $\ext{\cQ}$. If it returns an orthogonal partial $s$-colouring, then Lemma~\ref{lem:restrict} gives a proper colouring of $D$ which is orthogonal to $\cQ$. Suppose that it returns a path partition of $\ext{D}$ whose $s$-norm is smaller than $N-\|\cQ\|$, and let $P_1',\dots,P_j'$ be the paths of $D$ defined in the proof of Lemma~\ref{lem:prefix} for this partition. As in that proof, the paths of this partition with more than $s$ vertices have at most $\min\{j,k\}s$ vertices outside $D$ in total, so $P_1',\dots,P_j'$ cover more than $\|\cQ\|+s(j-\min\{j,k\})$ vertices. If $j>k$, we delete $j-k$ of them with at most $s$ vertices each, which is possible because $(k+1)(s+1)>n$. We obtain a $k$-pack of $D$ which covers more vertices than $\cQ$. Thus one call of the procedure and a polynomial amount of additional work give a colouring orthogonal to $\cQ$ or a $k$-pack which covers more vertices than $\cQ$.
\end{remark}

\subsection{Consequences for path packs}

For $s=2$, Conjecture~\ref{conj:berge} is a theorem of Berger and Hartman~\cite{BH2}, and we obtain the following result.

\begin{corollary}\label{cor:orth2}
Let $D$ be a digraph with $n$ vertices and let $1\le k\le n$. Suppose that $\lambda_j(D)\le\lambda_k(D)+2(j-k)$ for every integer $j$ with $k<j\le n$; this holds, for instance, if $D$ does not contain $k+1$ vertex-disjoint paths of order $3$. Then every family of $k$ vertex-disjoint paths of $D$ which covers $\lambda_k(D)$ vertices has an orthogonal proper colouring with at most two colour classes of size greater than $1$.
\end{corollary}

\begin{proof}
Let $\cQ$ be such a family. If $\cQ$ covers all vertices of $D$, we take the colouring in which every colour class has one vertex. Otherwise, by Lemma~\ref{lem:prefix} with $s=2$, $\ext{\cQ}$ is a $2$-optimal path partition of $\ext{D}$. By the theorem of Berger and Hartman~\cite{BH2}, it has an orthogonal partial $2$-colouring, and Lemma~\ref{lem:restrict} gives the required colouring of $D$.
\end{proof}

\begin{proof}[Proof of Corollary~\ref{cor:orth}]
If $k\ge\lfloor n/3\rfloor$, then $3(k+1)>n$, so $D$ does not contain $k+1$ vertex-disjoint paths of order $3$, and Corollary~\ref{cor:orth2} applies.
\end{proof}

\begin{remark}\label{rem:criterion}
There is also a sufficient condition in terms of the given paths. Let $1\le k\le n$, and let $\cQ$ be a family of $k$ vertex-disjoint paths of $D$ with $\|\cQ\|=\lambda_k(D)$ such that every path of $\cQ$ has order $1$ or order at least $\lambda(D)-1$. Then $\cQ$ has an orthogonal proper colouring. To see this, we may assume that $\cQ$ does not cover all vertices of $D$, and we let $s=\lfloor n/(k+1)\rfloor$, so that $\ext{\cQ}$ is $s$-optimal as in the proof of Theorem~\ref{thm:orth}. Since $\lambda(\ext{D})=s+\lambda(D)$, every path of $\ext{\cQ}$ has order at most $s+1$ or at least $\lambda(\ext{D})-1$. Herskovics~\cite[Theorem~3.3]{Herskovics} proved that $s$-optimal path partitions with this property have orthogonal partial $s$-colourings, and Lemma~\ref{lem:restrict} applies.
\end{remark}

\subsection{The two inequalities of Linial}\label{sec:identities}

The constructions of this section also relate the two inequalities of Conjectures~\ref{conj:primal} and~\ref{conj:dual} to each other. For this we need one more construction. For positive integers $t$ and $k$, let $M_{t,k}$ denote the digraph whose vertex set is the union of $t$ pairwise disjoint sets $U_1,\dots,U_t$ of size $k$ and whose arcs are all pairs $uv$ with $u\in U_i$ and $v\in U_j$ for some $i<j$. For a digraph $D$ and a positive integer $t$, let $\cB_t(D)$ be the family of all sets $A\subseteq V(D)$ which are the union of at most $t$ stable sets of $D$. The following lemma is also the starting point of the bounds in~\cite{PartII}.

\begin{lemma}\label{lem:blowup}
Let $D$ be a digraph, let $k$ and $t$ be positive integers, and let $D'$ be the disjoint union of $D$ and $M_{t,k}$. Then for every proper colouring $\cC$ of $D'$ there is a set $A\in\cB_t(D)$ such that the $k$-norm of $\cC$ is at least $kt+\chi_k(D-A)$.
\end{lemma}

\begin{proof}
Every colour class of $\cC$ meets at most one of the sets $U_1,\dots,U_t$, because vertices in different sets $U_i$ are adjacent. Let $I$ be the set of all indices $i$ such that some colour class with at least $k$ vertices meets $U_i$, and for every $i\in I$ choose such a class $C_i$. The classes $C_i$ with $i\in I$ are distinct. Let $A=\bigcup_{i\in I}(C_i\cap V(D))$. Then $A$ is the union of at most $t$ stable sets of $D$. The nonempty sets $C\cap V(D)$, where $C$ ranges over the colour classes of $\cC$ different from all $C_i$, form a proper colouring $\cC'$ of $D-A$. We compare the $k$-norms of $\cC$ and $\cC'$. Each class $C_i$ with $i\in I$ contributes $k$ to the $k$-norm of $\cC$. Let $C$ be one of the other classes. If $|C|\ge k$, then $C$ contributes $k\ge\min\{k,|C\cap V(D)|\}$. If $|C|<k$, then $C$ contributes $|C|=|C\cap V(D)|+|C\cap V(M_{t,k})|$. Moreover, for $i\notin I$ every vertex of $U_i$ lies in a class with fewer than $k$ vertices, and this class is not among the chosen ones. Hence the classes with fewer than $k$ vertices contain at least $k(t-|I|)$ vertices of $M_{t,k}$ in total, and we obtain that the $k$-norm of $\cC$ is at least
\[
k|I|+k(t-|I|)+\sum_{C'\in\cC'}\min\{k,|C'|\}\ge kt+\chi_k(D-A).\qedhere
\]
\end{proof}

\begin{proposition}\label{prop:identities}
Let $D$ be a digraph with $n$ vertices, and let $k$ and $s$ be positive integers such that $(k+1)(s+1)>n$. Let $J$ be the disjoint union of $D$ and $M_{s,k}$. Then
\[
\lambda_k(J)-\chi_k(J)=\alpha_s(D)-\pi_s(D).
\]
If, in addition, $k\le n$, and $\ext{D}$ is the digraph defined in Section~\ref{sec:prefix}, then
\[
\alpha_s(\ext{D})-\pi_s(\ext{D})=\lambda_k(D)-\chi_k(D).
\]
\end{proposition}

\begin{proof}
Let $N=n+ks$, which is the number of vertices of $J$ and of $\ext{D}$. Since $(k+1)(s+1)>n$, a family of pairwise disjoint subsets of $V(D)$ contains at most $k$ sets with more than $s$ elements, and at most $s$ sets with more than $k$ elements. We first express $\pi_s(D)$ and $\chi_k(D)$ in a suitable form.

Let $\cP$ be an $s$-optimal path partition of $D$, and let $j$ be the number of its paths with more than $s$ vertices. Then $j\le k$, and as in the proof of Lemma~\ref{lem:saving} we have $n-\pi_s(D)\le\lambda_j(D)-sj$. Together with Lemma~\ref{lem:saving}, and since $\lambda_j(D)=\lambda_n(D)$ for $j>n$, this shows that
\[
n-\pi_s(D)=\max\{\lambda_j(D)-sj : 0\le j\le k\}.
\]
Next, let $0\le t\le s$, and let $A_1,\dots,A_t$ be pairwise disjoint stable sets of $D$ which together contain $\alpha_t(D)$ vertices. The nonempty sets among them and the sets $\{v\}$ for the remaining vertices $v$ form a proper colouring of $D$ with $k$-norm at most $kt+n-\alpha_t(D)$. Conversely, let $\cC$ be a proper colouring of $D$ with $k$-norm $\chi_k(D)$, and let $t$ be the number of its colour classes with more than $k$ vertices. Then $t\le s$, these $t$ classes contain at most $\alpha_t(D)$ vertices, and the $k$-norm of $\cC$ is $kt$ plus the number of vertices in the other classes. Hence
\[
\chi_k(D)=\min\{kt+n-\alpha_t(D) : 0\le t\le s\}.
\]

\emph{The digraph $J$.} Every path of $M_{s,k}$ has at most $s$ vertices, and $M_{s,k}$ contains $k$ vertex-disjoint paths of order $s$. Hence a $k$-pack of $J$ which has $j$ paths in $D$ covers at most $\lambda_j(D)+(k-j)s$ vertices, and this number is attained for every $j\in\{0,\dots,k\}$. By the first formula above,
\[
\lambda_k(J)=ks+\max\{\lambda_j(D)-sj : 0\le j\le k\}=N-\pi_s(D).
\]
We claim that $\chi_k(J)=N-\alpha_s(D)$. Let $A_1,\dots,A_s$ be pairwise disjoint stable sets of $D$ which together contain $\alpha_s(D)$ vertices. The sets $A_i\cup U_i$ for $1\le i\le s$ and the sets $\{v\}$ for the remaining vertices $v$ of $D$ form a proper colouring of $J$ with $k$-norm at most $ks+n-\alpha_s(D)$. For the converse inequality, let $\cC$ be a proper colouring of $J$. By Lemma~\ref{lem:blowup}, applied with $t=s$, there is a set $A\in\cB_s(D)$ such that the $k$-norm of $\cC$ is at least $ks+\chi_k(D-A)$. It suffices to show that $\chi_k(D-A)\ge n-\alpha_s(D)$. Let $A_1,\dots,A_s$ be pairwise disjoint stable sets of $D$ with union $A$, some of which may be empty, and let $\cC'$ be a proper colouring of $D-A$ with $k$-norm $\chi_k(D-A)$. Let $B_1,B_2,\dots,B_c$ be the sets of $\cC'$ and the sets $A_1,\dots,A_s$, numbered so that $|B_1|\ge|B_2|\ge\dots\ge|B_c|$. These sets are pairwise disjoint stable sets of $D$ whose union is $V(D)$, and $c\ge s$. The sets $B_1,\dots,B_s$ contain at most $\alpha_s(D)$ vertices, and $|B_i|\le k$ for every $i>s$. Hence
\[
n-\alpha_s(D)\le\sum_{i>s}|B_i|=\sum_{i=1}^{c}\min\{k,|B_i|\}-\sum_{i=1}^{s}\min\{k,|B_i|\}\le\sum_{i=1}^{c}\min\{k,|B_i|\}-\sum_{i=1}^{s}\min\{k,|A_i|\} ,
\]
where the last inequality holds because $B_1,\dots,B_s$ are $s$ largest sets among $B_1,\dots,B_c$. The right-hand side is the $k$-norm of $\cC'$. This proves the claim, and the first identity of the proposition follows.

\emph{The digraph $\ext{D}$.} Let $k\le n$. By Lemma~\ref{lem:prefix}, $\pi_s(\ext{D})=N-\lambda_k(D)$. Every stable set of $\ext{D}$ is contained in $V(D)$ or disjoint from $V(D)$, and a stable set which is disjoint from $V(D)$ contains at most one vertex of each of the tournaments $W_1,\dots,W_k$. Moreover, for every $t\in\{0,\dots,s\}$ there are $s-t$ pairwise disjoint stable sets of $\ext{D}$ each of which contains exactly one vertex of each tournament. Hence
\[
\alpha_s(\ext{D})=\max\{\alpha_t(D)+k(s-t) : 0\le t\le s\}=N-\min\{kt+n-\alpha_t(D) : 0\le t\le s\}=N-\chi_k(D),
\]
and the second identity follows.
\end{proof}

Proposition~\ref{prop:identities} shows that each of Conjectures~\ref{conj:primal} and~\ref{conj:dual} can be derived directly from the other. Suppose first that $\pi_s(G)\le\alpha_s(G)$ for all digraphs $G$ and all positive integers $s$. Let $D$ be a digraph with $n$ vertices and let $k$ be a positive integer. If $k\ge n$, then $\chi_k(D)\le n=\lambda_k(D)$. If $k<n$, let $s=\lfloor n/(k+1)\rfloor$. Then $s\ge1$ and $(k+1)(s+1)>n$, and the second identity gives $\lambda_k(D)-\chi_k(D)=\alpha_s(\ext{D})-\pi_s(\ext{D})\ge0$. Conversely, suppose that $\chi_k(G)\le\lambda_k(G)$ for all digraphs $G$ and all positive integers $k$. Let $D$ be a digraph with $n$ vertices and let $s$ be a positive integer. If $s\ge n$, then $\pi_s(D)=n=\alpha_s(D)$. If $s<n$, let $k=\lfloor n/(s+1)\rfloor$. Then $k\ge1$ and $(k+1)(s+1)>n$, and the first identity gives $\alpha_s(D)-\pi_s(D)=\lambda_k(J)-\chi_k(J)\ge0$. In both cases the auxiliary digraph has $n+ks<2n$ vertices.

\section{Concluding remarks}\label{sec:remarks}

Theorem~\ref{thm:orth} separates the problem of finding a colouring which is orthogonal to a family of $k$ paths covering $\lambda_k(D)$ vertices from the additional requirement of Conjecture~\ref{conj:berge} that the vertices of every short path of a path partition receive distinct colours. If the assumption on cliques in Theorem~\ref{thm:orth}\ref{it:or3} could be removed, the two conjectures would be equivalent.

\begin{question}\label{q:clique}
Does Conjecture~\ref{conj:ahh} imply Conjecture~\ref{conj:berge}?
\end{question}

The proof of Theorem~\ref{thm:orth} does not give this. Already for $s=4$, in the partial colouring constructed in Case~3 of that proof the two ends of a short path with three vertices may lie in the same set if they are not adjacent.

\section*{Use of AI tools}

The authors used OpenAI's ChatGPT to help develop and check the proofs, including the reductions for
orthogonal colourings, and to prepare and revise the text.

\end{document}